\documentclass[12pt,leqno]{amsart}

\usepackage[T1]{fontenc}

\usepackage[
  a4paper,
  top=1.2in,
  bottom=1.2in,
  left=1in,
  right=1in,
  headheight=0.5in,
  footskip=0.5in
]{geometry}

\usepackage[none]{hyphenat}  

\usepackage{amssymb}   
\usepackage{mathrsfs}  
\IfFileExists{accents.sty}{\usepackage{accents}}{}   
\IfFileExists{mathdots.sty}{\usepackage{mathdots}}{}  
\usepackage{nccmath}   
\IfFileExists{stmaryrd.sty}{\usepackage{stmaryrd}}{}  
\usepackage{marvosym}  
\usepackage{scalerel}
\usepackage{xurl}

\usepackage{graphicx}  
\usepackage[dvipsnames]{xcolor}
\usepackage{tikz}     
\usepackage{float}    

\usepackage[format=plain,justification=centering]{caption}
\usepackage{subfig}   

\usepackage[shortlabels]{enumitem}
\setlist[itemize,enumerate]{leftmargin=11mm}

\usepackage{comment}

\usepackage[foot]{amsaddr}
\usepackage[nodayofweek]{datetime}

\IfFileExists{keytheorems.sty}{\usepackage[thmtools-compat]{keytheorems}}{\usepackage{thmtools,thm-restate}}

\usepackage{cite}

\usepackage{hyperref}
\hypersetup{
  colorlinks=true,
  linkcolor=black,
  urlcolor=Blue,
  citecolor=black
}

\usepackage[capitalise,nameinlink]{cleveref}

\crefname{conjecture}{Conjecture}{Conjectures}
\crefname{question}{Question}{Questions}
\crefname{observation}{Observation}{Observations}

\IfFileExists{keytheorems.sty}{%
\newkeytheorem{theorem}[parent=section]

\newkeytheorem{
  statement,lemma,proposition,corollary,conjecture,
  question,observation,claim,fact
}[sibling=theorem,style=plain]

\newkeytheorem{axiom,definition,example}[
  sibling=theorem,
  style=definition
]

\newkeytheorem{remark}[sibling=theorem,style=remark]

}{%
\newtheorem{theorem}{Theorem}[section]

\newtheorem{lemma}[theorem]{Lemma}

\newtheorem{corollary}[theorem]{Corollary}
\newtheorem{conjecture}[theorem]{Conjecture}

\newtheorem{observation}[theorem]{Observation}

\theoremstyle{definition}

\theoremstyle{remark}

\theoremstyle{plain}
}

\newcommand{\mf}{\mathfrak}
\newcommand{\mca}{\mathcal}
\newcommand{\poi}{\mathbb{N}}
\newcommand{\tw}{\mathsf{tw}}

\newcommand{\dist}{\mathsf{dist}}

\newcounter{tbox}
\crefname{tbox}{Statement}{Statements}

\newcommand{\sta}[1]{%
  \par\medskip\medskip
  \refstepcounter{tbox}%
  \noindent
  \parbox{\linewidth}{(\thetbox) \emph{#1}}%
  \par\vspace*{0.3cm}%
}

\newcommand{\mylongtitle}[1]{%
  \ifodd\value{page}%
    \protect\parbox{0.97\linewidth}{#1}\hfill
  \else
    \hfill\protect\parbox{0.97\linewidth}{#1}%
  \fi
}

\usepackage{letterspace}
\title[Boundary classes of unbounded treewidth]{Boundary classes of unbounded treewidth}

\author{Sepehr Hajebi$^{\ast\dagger}$}

\thanks{$^{\ast}$ Department of Mathematics, University of Toronto,
  Toronto, Ontario, Canada.}
\thanks{$^{\dagger}$ Supported by the Canada Postdoctoral Research Award (CPRA) program.}

\date{\today}

\begin{document}
\begin{abstract}
\textls[-15]{We prove a conjecture of Cocks, that the class of all complete graphs and the class of all complete bipartite graphs are the only minimal hereditary graph classes of unbounded treewidth.}
\end{abstract}
\maketitle

\vspace{-5mm}
\section{Introduction}
We denote by $\poi$ the set of all positive integers and by $2^X$ the set of all subsets of a set $X$. Graphs in this paper are finite and have no loops or parallel edges. A \textit{class} is a set of graphs taken up to isomorphism. For graphs $G$ and $H$, we say that $G$ is \textit{$H$-free} if $G$ has no induced subgraph isomorphic to $H$. For standard graph-theoretic terminology not defined here, we refer the reader to~\cite{diestel}. Let $G$ be a graph with vertex set $V(G)$ and edge set $E(G)$. A \textit{tree decomposition} of $G$ is a pair $(T,\beta)$, where $T$ is a tree and $\beta\colon V(T)\to 2^{V(G)}$ is a function such that for every edge $uv\in E(G)$, there exists $x\in V(T)$ such that $u,v\in\beta(x)$, and for every $v\in V(G)$, the set $\{x\in V(T):v\in\beta(x)\}$ induces a non-null connected subgraph of $T$. The \textit{treewidth} of $G$, denoted by $\tw(G)$, is the least $w\in\poi\cup\{0\}$ for which $G$ has a tree decomposition $(T,\beta)$ with $|\beta(x)|\leq w+1$ for all $x\in V(T)$. A class $\mca{G}$ has \textit{bounded treewidth} if there exists $c\in\poi$ such that $\tw(G)\leq c$ for every $G\in\mca{G}$, and $\mca{G}$ has unbounded treewidth if there is no such $c\in\poi$.
\medskip

Bounded treewidth plays a key role in nearly every corner of structural and algorithmic graph theory. As such, there is great interest in studying what it takes for a class to have bounded treewidth. A classical result in this direction is the Grid Theorem of Robertson and Seymour~\cite{GMV}, which, in one of many equivalent formulations, asserts that

\begin{theorem}[Robertson and Seymour~\cite{GMV}]\label{thm:RSGMV}
Let $\mca{F}$ be the class of planar graphs. Then a minor-closed class $\mca{G}$ has bounded treewidth if and only if $\mca{G}\cap\mca{F}$ has bounded treewidth.
\end{theorem}

Motivated by \Cref{thm:RSGMV} (with a delay of a mere thirty years), recently there has been substantial interest in understanding bounded treewidth in induced-subgraph-closed -- also known as \textit{hereditary} -- classes. Despite tremendous effort~\cite{bbconstruction, tw2, tw3, tw4, tw5, tw6, tw7, tw8, tw9, tw10, tw11, tw13, tw12, tw14, tw15, tw19, tw17, tw18, tw16, chordalehf, polypw, layeredwheels, newlayeredwheels, secondlayeredwheels, lozin}, a full characterization of hereditary classes of bounded treewidth remains unknown, and there is now evidence that such a characterization is unlikely to turn out nearly as neat as in the minor-closed case. A result of Alecu, Bonnet, Bureo Villafana and Trotignon~\cite{newlayeredwheels} shows (in one formulation) that any graph class $\mca{F}$ satisfying the statement ``A hereditary class $\mca{G}$ has bounded treewidth if and only if $\mca{G}\cap\mca{F}$ has bounded treewidth'' must be complicated enough that its closure under taking induced subgraphs contains all graphs. There is, however, another equivalent reading of the Grid Theorem:

\begin{theorem}[Robertson and Seymour~\cite{GMV}]\label{thm:RSGMV2}
Let $\mca{G}$ be a minor-closed class of unbounded treewidth such that every proper minor-closed subclass of $\mca{G}$ has bounded treewidth. Then $\mca{G}$ is the class of all planar graphs.
\end{theorem}

Daniel Cocks~\cite{cocks} made a beautiful conjecture proposing an analog of \Cref{thm:RSGMV2} for hereditary classes:

\begin{conjecture}[Cocks; equivalent to {\cite[Conjecture~1.5]{cocks}}]\label{conj:cocks}
Let $\mca{G}$ be a hereditary class of unbounded treewidth such that every proper hereditary subclass of $\mca{G}$ has bounded treewidth. Then $\mca{G}$ is either the class of complete graphs or the class of complete bipartite graphs.
\end{conjecture}

In this paper, we prove \Cref{conj:cocks}, or, to be accurate, a reformulation of it. For $\nu,\tau\in\poi$, we say that a graph $G$ is \textit{$(\nu,\tau)$-thin} if $\tw(G')\leq\tau$ for every induced subgraph $G'$ of $G$ with $|V(G')|\leq\nu$. Our main result is the following:

\begin{restatable}{theorem}{thin}\label{thm:main}
Let $\mca{G}$ be a hereditary class of unbounded treewidth that excludes at least one complete graph and at least one complete bipartite graph. Then there exists $\tau\in\poi$ such that for every $\nu\in\poi$, the class of all $(\nu,\tau)$-thin graphs in $\mca{G}$ has unbounded treewidth.
\end{restatable}

Let us prove right away that

\begin{theorem}\label{thm:equivalent}
    \Cref{conj:cocks} and \Cref{thm:main} are equivalent.
\end{theorem}
\begin{proof}
First, we prove that \Cref{thm:main} implies \Cref{conj:cocks}. Let $\mca{G}$ be a hereditary class of unbounded treewidth such that every proper hereditary subclass of $\mca{G}$ has bounded treewidth, and suppose for a contradiction that $\mca{G}$ is neither the class of complete graphs nor the class of complete bipartite graphs. It follows that $\mca{G}$ contains neither all complete graphs nor all complete bipartite graphs. Thus, by \Cref{thm:main}, there exists $\tau\in\poi$ such that for every $\nu\in\poi$, the class of all $(\nu,\tau)$-thin graphs in $\mca{G}$ has unbounded treewidth. Since $\mca{G}$ has unbounded treewidth, we may choose $H\in\mca{G}$ with $\tw(H)>\tau$. Let $\mca{G}'$ be the class of all $(|V(H)|,\tau)$-thin graphs in $\mca{G}$. Then $\mca{G}'$ is hereditary and has unbounded treewidth. But $H\in\mca{G}\setminus\mca{G}'$, so $\mca{G}'$ is a proper subclass of $\mca{G}$, a contradiction.

Next, assume that \Cref{conj:cocks} is true. Let $\mca{G}$ be a hereditary class of unbounded treewidth that excludes at least one complete graph and at least one complete bipartite graph, and suppose for a contradiction that for every $\tau\in\poi$, there exists $\nu_{\tau}\in\poi$ for which the class $\mca{G}_{\tau}$ of all $(\nu_{\tau},\tau)$-thin graphs in $\mca{G}$ has bounded treewidth. Fix an enumeration $H_1,H_2,\ldots$ of all finite graphs, and define the classes $(\mca{C}_i:i\in\poi\cup\{0\})$ recursively as follows. Let $\mca{C}_0=\mca{G}$, and for every $i\in\poi$, if the class of all $H_i$-free graphs in $\mca{C}_{i-1}$ has unbounded treewidth, then let $\mca{C}_i$ be this class, and otherwise, let $\mca{C}_i=\mca{C}_{i-1}$. Observe that $\mca{G}=\mca{C}_0\supseteq\mca{C}_1\supseteq\mca{C}_2\supseteq\cdots$ is a descending chain of hereditary classes of unbounded treewidth. Let $\mca{C}=\bigcap_{i=0}^{\infty}\mca{C}_i$. It follows that $\mca{C}$ is a hereditary class that excludes at least one complete graph and at least one complete bipartite graph.

We claim that every proper hereditary subclass of $\mca{C}$ has bounded treewidth. To see this, suppose for a contradiction that $\mca{C}$ has a proper hereditary subclass $\mca{C}'$ of unbounded treewidth. Choose $i\in\poi$ such that $H_i\in\mca{C}\setminus\mca{C}'$. Since $\mca{C}'$ is hereditary, every graph in $\mca{C}'$ is $H_i$-free, and so the class of all $H_i$-free graphs in $\mca{C}$ has unbounded treewidth. Since $\mca{C}\subseteq\mca{C}_{i-1}$, it follows that the class of all $H_i$-free graphs in $\mca{C}_{i-1}$ has unbounded treewidth. But then from the choice of $\mca{C}_i$, it follows that $H_i\notin\mca{C}_i$, contrary to the fact that $H_i\in\mca{C}\subseteq\mca{C}_i$. The claim follows.

Now, fix $\tau\in\poi$. Since $\mca{G}_{\tau}$ has bounded treewidth, for every $i\in\poi$, we have $\mca{C}_i\not\subseteq\mca{G}_{\tau}$. Thus, $\mca{C}_i$ contains a graph that is not $(\nu_{\tau},\tau)$-thin, and so, since $\mca{C}_i$ is hereditary, there is a graph $H_{\tau,i}\in\mca{C}_i$ with $\tw(H_{\tau,i})>\tau$ and $|V(H_{\tau,i})|\leq\nu_{\tau}$. Since there are at most $2^{\nu_{\tau}^2}$ graphs on at most $\nu_{\tau}$ vertices, it follows that there exists $i_{\tau}\in\poi$ for which $H_{\tau,i_{\tau}}\in\mca{C}_i$ for infinitely many $i\in\poi$, which in turn implies that $H_{\tau,i_{\tau}}\in\mca{C}$.  

We deduce that $\{H_{\tau,i_{\tau}}:\tau\in\poi\}\subseteq\mca{C}$. But then $\mca{C}$ has unbounded treewidth because $\tw(H_{\tau,i_{\tau}})>\tau$ for every $\tau\in\poi$, contrary to the assumption that \Cref{conj:cocks} is true.
\end{proof}

Along the lines of \Cref{thm:RSGMV}, \Cref{conj:cocks} is also equivalent to (the ``if'' implication of) the following characterization (of sorts) of hereditary classes of bounded treewidth. This equivalence is straightforward to check, so we omit the details.

\begin{corollary}\label{cor:cockschar}
A hereditary class $\mca{G}$ has bounded treewidth if and only if $\mca{G}$ excludes at least one complete graph and at least one complete bipartite graph, and every proper hereditary subclass of $\mca{G}$ has bounded treewidth.
\end{corollary}

\section{Proof of Theorem~\ref{thm:main}}
\subsection{Preliminaries}\label{subsec:notation} Here we introduce some basic notation and terminology that we will use throughout. More specialized definitions will appear just before their first use.

For integers $k,k'$, we write $\{k,\ldots,k'\}$ for the set of all integers that are at least $k$ and at most $k'$. Let $G$ be a graph. An (\textit{induced}) \textit{path in $G$} is an (induced) subgraph of $G$ that is a path. The \textit{length} of a path is its number of edges. For $u,v\in V(G)$, we denote by $\dist_G(u,v)$ the \textit{distance between $u$ and $v$ in $G$}, that is, the length of a shortest path in $G$ from $u$ to $v$ (which is necessarily induced), or $\infty$ if there is no such path. Let $X\subseteq V(G)$ be nonempty. For $v\in V(G)$, we define $\dist_G(v,X)=\min\{\dist_G(v,x):x\in X\}$. We denote by $G[X]$ and $G\setminus X$ the induced subgraphs of $G$ with vertex sets $X$ and $V(G)\setminus X$, and by $N_G(X)$ the set of all vertices in $V(G)\setminus X$ with at least one neighbor in $X$. When $X=\{x\}$, we write $N_G(x)$ instead of $N_G(\{x\})$, and define $N_G[x]=N_G(x)\cup\{x\}$. We say that $X,Y\subseteq V(G)$ are \textit{anticomplete in $G$} if $X\cap Y=\varnothing$ and there is no edge in $G$ with an end in $X$ and an end in $Y$. If $X=\{x\}$, we say that \textit{$x$ is anticomplete to $Y$ in $G$} to mean that $\{x\}$ and $Y$ are anticomplete.

Recall that a \textit{minor} of a graph $G$ is a graph obtained from $G$ by removing vertices, removing edges, and contracting edges, and an \textit{induced minor} of $G$ is a graph obtained from $G$ by only removing vertices and contracting edges (the loops and parallel edges arising from contracting edges are automatically removed). Minors and induced minors may equivalently be defined using ``models.'' For graphs $G$ and $H$, an \textit{$H$-model in $G$} is a tuple $\mf{m}=(A_v:v\in V(H))$ of pairwise disjoint nonempty subsets of $V(G)$ such that $G[A_v]$ is connected for every $v\in V(H)$, and for every $uv\in E(H)$, $A_u$ and $A_v$ are not anticomplete in $G$. We say that $\mf{m}$ is \textit{induced} if, in addition, for all distinct vertices $u,v\in V(H)$ with $uv\notin E(H)$, $A_u$ and $A_v$ are anticomplete in $G$. It is straightforward to observe that $G$ has an (induced) minor isomorphic to $H$ if and only if there is an (induced) $H$-model in $G$. When $H=K_{p,q}$ for $p,q\in\poi$, we denote a $K_{p,q}$-model $\mf{c}$ in $G$ by the ordered $(p+q)$-tuple $(A_1,\ldots,A_p;B_1,\ldots,B_q)$ to mean that:
\begin{itemize}[itemsep=1.5mm,topsep=3pt]
    \item $A_1,\ldots,A_p,B_1,\ldots,B_q\subseteq V(G)$ are pairwise disjoint, and $G[A_1],\ldots,G[A_p]$ and $G[B_1],\allowbreak\ldots,G[B_q]$ are all connected;
    \item for all $i\in\{1,\ldots,p\}$ and $j\in\{1,\ldots,q\}$, $A_i$ and $B_j$ are not anticomplete in $G$; and
    \item if $\mf{c}$ is induced, then $A_1,\ldots,A_p$ are pairwise anticomplete in $G$, and $B_1,\ldots,B_q$ are pairwise anticomplete in $G$.
\end{itemize}
We say that $\mf{c}$ is a \textit{$(p,q)$-constellation in $G$} if $\mf{c}$ is induced, we have $|A_1|=\cdots=|A_p|=1$, and each of $G[B_1],\ldots,G[B_q]$ is a path.

A \textit{subdivision} of a graph $H$ is a graph $H'$ obtained from $H$ by replacing the edges of $H$ with pairwise internally disjoint paths of nonzero length between the corresponding ends. We say that $H'$ is a \textit{$(\geq d)$-subdivision} of $H$ if each edge of $H$ is replaced by a path of length at least $d+1$, and $H'$ is a \textit{$d$-subdivision} of $H$ if each edge of $H$ is replaced by a path of length exactly $d+1$. A \textit{proper subdivision} of $H$ is a $(\geq 1)$-subdivision of $H$.

\subsection{Sparsifying chunks with no short path over a wall}\label{subsec:noshortpath}

The main technical tool in the proof of \Cref{thm:main} is the following lemma:

\begin{restatable}{lemma}{bnddtdintersect}\label{lem:bnddtdintersect}
For all $q,r,s\in\poi$ with $s\geq 2$, there exists $c_{\ref{lem:bnddtdintersect}}=c_{\ref{lem:bnddtdintersect}}(q,r,s)\in\poi$ with the following property. Let $t\geq 2$ be an integer, let $G$ be a $K_t$-free graph with $\tw(G)\geq c_{\ref{lem:bnddtdintersect}}$ and no induced minor isomorphic to $K_{s,s}$, and let $S\subseteq V(G)$ such that there is no path of length $r$ in $G[S]$. Then there exists $X\subseteq V(G)$ with $\tw(G[X])\geq q$ and $\tw(G[X\cap S])\leq t^{s-1}+2$.
\end{restatable}

To prove \Cref{lem:bnddtdintersect}, we need Ramsey's theorem:

\begin{theorem}[Ramsey~\cite{multiramsey}]\label{thm:ramsey}
For all $s,t\in\poi$, every $K_t$-free graph on at least $t^{s-1}$ vertices has a stable set of cardinality $s$.
\end{theorem}

The key step in the proof of \Cref{lem:bnddtdintersect} is to prove \Cref{lem:partition} below. For a tree $T$ and vertices $u,v\in V(T)$, we denote by $T_{u,v}$ the unique (induced) path in $T$ from $u$ to $v$. A \textit{rooted tree} is a pair $(T,u)$ such that $T$ is a tree and $u\in V(T)$. Let $(T,u)$ be a rooted tree. The \textit{radius} of $(T,u)$ is the maximum of $\dist_T(u,v)$ over all $v\in V(T)$ (or, equivalently, over all leaves $v$ of $T$). For $v\in V(T)$, an \textit{ancestor of $v$ in $(T,u)$} is a vertex in $V(T_{u,v})\setminus\{v\}$, and for $v\neq u$, the \textit{parent of $v$ in $(T,u)$} is the unique neighbor of $v$ in $T_{u,v}$. For $v\in V(T)$, a \textit{descendant of $v$ in $(T,u)$} is a vertex of $T$ of which $v$ is an ancestor, and a \textit{child of $v$ in $(T,u)$} is a vertex of $T$ of which $v$ is the parent. Given a rooted tree $(T,u)$, a \textit{rooted subtree of $(T,u)$} is a rooted tree $(T',u')$ such that $T'$ is an (induced) subgraph of $T$, and for all $v\in V(T')$, every child of $v$ in $(T',u')$ is also a child of $v$ in $(T,u)$. Let $G$ be a connected graph. A \textit{DFS tree in $G$} is a rooted tree $(T,u)$ where $T$ is a spanning subgraph of $G$, and for every $vv'\in E(G)$, one of $v,v'$ is an ancestor of the other in $(T,u)$. It is well known that every (nonnull) connected graph has a DFS tree \cite{diestel}.

\begin{lemma}\label{lem:partition}
Let $r,s,t\in\poi$ with $s,t\geq 2$, and let $G$ be a $K_t$-free graph with no induced minor isomorphic to $K_{s,s}$, and assume that there is no path of length $r$ in $G$. Then there exists a partition of $V(G)$ into some $p\in\poi$ sets $V_1,\ldots,V_p$ such that the following hold:
\begin{itemize}[itemsep=1.5mm,topsep=3pt]
\item For every $i\in\{1,\ldots,p\}$, $G[V_i]$ is connected and $|V_i|\leq s^{r^2}$.
\item Let $b\in\poi$ and let $Y_1,\ldots,Y_p\subseteq V(G)$ such that $Y_i\subseteq V_i$ and $|Y_i|\leq b$ for every $i\in\{1,\ldots,p\}$. Then there exist $Z_1,\ldots,Z_p\subseteq V(G)$ such that $Y_i\subseteq Z_i\subseteq V_i$ and $G[Z_i]$ is connected for every $i\in\{1,\ldots,p\}$, and $\tw(G[Z_1\cup\cdots\cup Z_p])\leq b+t^{s-1}-1$.
\end{itemize}
\end{lemma}
\begin{proof}
We may assume that $G$ is connected (and otherwise apply the result to each component of $G$). Fix a DFS tree $(T,u)$ in $G$. In particular, $T$ is a subgraph of $G$ with $V(T)=V(G)$, and for every edge $vv'\in E(G)$, one of $v,v'$ is an ancestor of the other in $(T,u)$. Also, $(T,u)$ has radius smaller than $r$ since there is no path of length $r$ in $G$. For every $v\in V(T)$, let $D_v$ be the set of all descendants of $v$ in $(T,u)$ together with $v$, and let $B_v=N_G(D_v)$. It follows that $G[D_v]$ is connected and $B_v\subseteq V(T_{u,v})\setminus\{v\}$ for all $v\in V(T)$.

Fix $v\in V(T)$. Let $C_v$ be the set of children of $v$ in $(T,u)$. For $B\subseteq V(T_{u,v})$, let $C_{B,v}$ be the set of all $w\in C_v$ with $B_w=B$. Choose $C'_v\subseteq C_v$ such that for every $B\subseteq V(T_{u,v})$,
\begin{itemize}[itemsep=1.5mm,topsep=3pt]
    \item if $|C_{B,v}|<s$, then $C_{B,v}\subseteq C'_v$, and
    \item if $|C_{B,v}|\geq s$, then $|C'_v\cap C_{B,v}|=s-1$.
\end{itemize}
In particular, $|C'_v\cap C_{B,v}|<s$ for every $B\subseteq V(T_{u,v})$.
\medskip

Let $F$ be the forest with $V(F)=V(T)=V(G)$ and $E(F)=\{vw:v\in V(T),\,w\in C'_v\}$. Let $F_1,\ldots,F_p$ be the components of $F$, where $p\in\poi$. We will show that the vertex sets $V_1,\ldots,V_p$ of $F_1,\ldots,F_p$, respectively, form the desired partition of $V(G)$.
\medskip

For each $i\in\{1,\ldots,p\}$, let $u_i$ be the unique vertex of $F_i$ for which $\dist_T(u,u_i)$ is as small as possible. Then $(F_i,u_i)$ is a rooted subtree of $(T,u)$ of radius smaller than $r$, and since $F_i$ is a spanning tree of $G[V_i]$, it follows that $G[V_i]$ is connected. Moreover, for every $v\in V_i$, since $T_{u,v}$ has at most $r$ vertices, and since $v\in B_w\subseteq V(T_{u,v})$ for every $w\in C_v$, it follows that the number of children of $v$ in $(F_i,u_i)$ is $|C'_v|\leq(s-1)2^{r-1}$. Consequently, for each $i\in\{1,\ldots,p\}$, since $(F_i,u_i)$ has radius smaller than $r$, it follows that
$$|V_i|\leq\sum_{j=0}^{r-1}\big((s-1)2^{r-1}\big)^j
    \leq \big(1+(s-1)2^{r-1}\big)^r
    \leq\left(s2^{r-1}\right)^r\leq s^{r^2};$$
the last inequality uses $s\geq 2$. Thus, $V_1,\ldots, V_p$ satisfy the first bullet in \Cref{lem:partition}.
\medskip

Next, we prove the second bullet of \Cref{lem:partition}. For every $h\in\{0,\ldots,r-1\}$, let $L_h=\{v\in V(T):\dist_T(u,v)=h\}$. Note that the sets $L_0,\ldots, L_{r-1}$ form a partition of $V(T)=V(G)$.  Let $b\in\poi$, and for each $i\in\{1,\ldots,p\}$, let $Y_i\subseteq V_i$ with $|Y_i|\leq b$. For every $i\in\{1,\ldots,p\}$, choose $Z_i\subseteq V_i$ with $Y_i\subseteq Z_i$ such that $G[Z_i]$ is connected, and subject to these properties,
$(|Z_i\cap L_0|,\ldots,|Z_i\cap L_{r-1}|)$ is minimum with respect to the lexicographic order on $\{0,\ldots,|V(G)|\}^r$. 

We will show that $Z_1,\ldots,Z_p$ satisfy the second bullet of \Cref{lem:partition}.  By the choice of $Z_i$, we have $Y_i\subseteq Z_i\subseteq V_i$, and $G[Z_i]$ is connected for each $i\in\{1,\ldots,p\}$. It remains to show that $\tw(G[Z])\leq b+t^{s-1}-1$, where $Z=Z_1\cup\cdots\cup Z_p$. For each $i\in\{1,\ldots,p\}$ and every $v\in V_i$, let $D'_v=D_v\cap V_i$. Note that $D'_v$ is indeed the set of all descendants of $v$ in $(F_i,u_i)$ together with $v$, and so $G[D'_v]$ is connected. We further show that:

\sta{\label{st:keptedges} For each $v\in V(G)$, every vertex in $B_v$ has a neighbor in $D'_v$ in $G$.}

Suppose for a contradiction that $B_v\not\subseteq N_G(D'_v)$ for some $v\in V(G)$. Choose such a vertex $v$ with $\dist_T(u,v)$ maximum. Let $i\in\{1,\ldots,p\}$ such that $v\in V_i$. Choose $x\in B_v$ anticomplete to $D'_v$ in $G$. Then $x\notin N_G(v)$, and since $x\in B_v$, it follows that $x\in B_w$ for some $w\in C_v$. By the construction of $C'_v$ and since $s\geq 2$, there exists a vertex $w'\in C_{B_w,v}\cap C'_v$. In particular, $vw'\in E(F_i)$, and so $D'_{w'}\subseteq D'_v\subseteq V_i$. But now since $x\in B_w=B_{w'}$ and $\dist_T(u,w')=\dist_T(u,v)+1$, it follows from the choice of $v$ that $x$ has a neighbor in $D'_{w'}\subseteq D'_v$ in $G$, a contradiction. This proves \eqref{st:keptedges}.

\sta{\label{st:rightsize} For every $i\in\{1,\ldots,p\}$ and every $v\in V_i$, we have $|B_v\cap Z_i|\leq |Y_i|\leq b$.}

Suppose not. Choose $i\in\{1,\ldots,p\}$ and $v\in V_i$ such that $|B_v\cap Z_i|>|Y_i|\geq 1$, and let $B=B_v\cap Z_i$. By \eqref{st:keptedges}, each vertex in $B$ has a neighbor in $G$ in $D'_v$. Since $B\subseteq Z_i$ is nonempty, and $G[D'_v]$ and $G[Z_i]$ are connected, it follows that $G[D'_v\cup Z_i]$ is connected. For each $y\in Y_i\subseteq Z_i$, let $P_y$ be a shortest path in $G[D'_v\cup Z_i]$ from $y$ to $D'_v$. Let $Z'_i=(\bigcup_{y\in Y_i}V(P_y))\cup D'_v$. 
Then $Y_i\subseteq Z'_i\subseteq D'_v\cup Z_i\subseteq V_i$, and $G[Z'_i]$ is connected because $G[D'_v]$ is connected. Since $B_v\subseteq V(T_{u,v})\setminus\{v\}$ and $D'_v\subseteq D_v$, it follows that $B_v\cap D'_v=\varnothing$. Recall also that by \eqref{st:keptedges}, each vertex in $B_v$ has a neighbor in $D'_v$. So, for each $y\in Y_i$, by the choice of $P_y$, we have $|B_v\cap V(P_y)|\leq 1$. We deduce that $|B_v\cap Z'_i|\leq |Y_i|$. In particular, since $|B_v\cap Z_i|>|Y_i|$, there exists a vertex $z_0\in B_v\cap Z_i$ such that $z_0\notin Z'_i$. Since $z_0\in V(T_{u,v})\setminus\{v\}$ and $Z'_i\setminus Z_i\subseteq D'_v\subseteq D_v$, we have $\dist_T(u,z_0)<\dist_T(u,v)\leq\dist_T(u,z)$
for every $z\in Z'_i\setminus Z_i$. Let $h_0=\min\{\dist_T(u,z):z\in Z_i\setminus Z'_i\}$. Then $h_0<\dist_T(u,z)$ for all $z\in Z'_i\setminus Z_i$. In particular, $Z'_i\cap L_h=Z_i\cap L_h$ for every $h\in\{0,\ldots,h_0-1\}$, and $|Z'_i\cap L_{h_0}|<|Z_i\cap L_{h_0}|$. But now $(|Z'_i\cap L_0|,\ldots,|Z'_i\cap L_{r-1}|)$ is lexicographically smaller than $(|Z_i\cap L_0|,\ldots,|Z_i\cap L_{r-1}|)$, a contradiction. This proves \eqref{st:rightsize}.

\sta{\label{st:smallB} We have $|B_{u_i}|\leq t^{s-1}-1$ for every $i\in\{1,\ldots,p\}$.}

Suppose for a contradiction that $|B_{u_i}|\geq t^{s-1}$ for some $i\in\{1,\ldots,p\}$. Then $u_i\neq u$ because $B_{u_i}\neq\varnothing$. In particular, $u_i$ has a parent $v$ in $(T,u)$. Since $G$ is $K_t$-free, by \Cref{thm:ramsey}, there is a stable set $\{x_1,\ldots,x_s\}$ of cardinality $s$ in $G[B_{u_i}]$. Also, by the choice of $u_i$, we have $u_i\notin C'_v$, and so $|C_{B_{u_i},v}|\geq s$. Let $y_1,\ldots,y_s\in C_{B_{u_i},v}$ be distinct. Then we have $B_{y_1}=\cdots=B_{y_s}=B_{u_i}$. In particular, for every $j\in\{1,\ldots,s\}$, we have $x_1,\ldots,x_s\in N_G(D_{y_j})$. But now, since $D_{y_1},\ldots,D_{y_s}$ are pairwise anticomplete in $G$ with $G[D_{y_1}],\ldots,G[D_{y_s}]$ all connected, it follows that $(\{x_1\},\ldots,\{x_s\};D_{y_1},\ldots,D_{y_s})$ is an induced $K_{s,s}$-model in $G$, a contradiction. This proves \eqref{st:smallB}.
\medskip

Now, define $\beta\colon V(T)\to 2^Z$ by $\beta(v)=(B_v\cup\{v\})\cap Z$ for every $v\in V(T)$. For each edge $vv'\in E(G[Z])$, one of $v,v'$ is an ancestor of the other in $(T,u)$; say $v'$ is an ancestor of $v$, and so $v'\in B_v$, which in turn implies that $v,v'\in(B_v\cup\{v\})\cap Z=\beta(v)$. Also, observe that for every $z\in Z$, we have
\[
    \{v\in V(T):z\in\beta(v)\}=\bigcup_{w\in D_z\cap N_G[z]}V(T_{z,w}),
\]
which clearly induces a subtree of $T$ (note that $z\in\beta(z)$). Therefore, $(T,\beta)$ is a tree decomposition of $G[Z]$. Furthermore, for each $i\in\{1,\ldots,p\}$ and every $v\in V_i$, note that every vertex in $B_v\setminus V_i$ is an ancestor of $u_i$ with a neighbor in $D_v\subseteq D_{u_i}$ in $G$. It follows that $B_v\setminus V_i\subseteq B_{u_i}$. Hence,
\[
    |\beta(v)|\leq |B_v\cap Z|+1
    \leq |B_v\cap Z_i|+|B_{u_i}|+1
    \leq b+t^{s-1},
\]
where the last inequality holds by \eqref{st:rightsize} and \eqref{st:smallB}. This completes the proof of \Cref{lem:partition}.
\end{proof}

Given a graph $G$ and a set $\mca{S}=\{S_1,\ldots,S_p\}$ of some $p\in\poi$ pairwise disjoint nonempty subsets of $V(G)$, we define the \textit{$\mca{S}$-contraction of $G$}, denoted by $G/\mca{S}$, as the graph with
\[
    V(G/\mca{S})=\left(V(G)\setminus\left(\bigcup_{i=1}^p S_i\right)\right)\cup\{v_1,\ldots,v_p\},
\]
where $v_1,\ldots,v_p$ are $p$ distinct vertices outside $V(G)$, and adjacency in $G/\mca{S}$ is as follows:

\begin{itemize}[itemsep=1.5mm,topsep=3pt]
    \item For distinct $v,v'\in V(G/\mca{S})\setminus\{v_1,\ldots,v_p\}$, we have $vv'\in E(G/\mca{S})$ if and only if $vv'\in E(G)$.
    \item For $v\in V(G/\mca{S})\setminus\{v_1,\ldots,v_p\}$ and $i\in\{1,\ldots,p\}$, we have $vv_i\in E(G/\mca{S})$ if and only if there is an edge in $G$ with $v$ as one end and the other end in $S_i$.
    \item For distinct $i,i'\in\{1,\ldots,p\}$, we have $v_iv_{i'}\in E(G/\mca{S})$ if and only if there is an edge in $G$ with an end in $S_i$ and an end in $S_{i'}$.
\end{itemize}

We will use the following well-known observation (the proof is straightforward):

\begin{observation}\label{obs:smallcontract}
Let $G$ be a graph and let $\mca{S}$ be a nonempty set of pairwise disjoint nonempty subsets of $V(G)$ of cardinality at most $\sigma\in \poi$. Then $\tw(G)<\sigma(\tw(G/\mca{S})+1)$.
\end{observation}

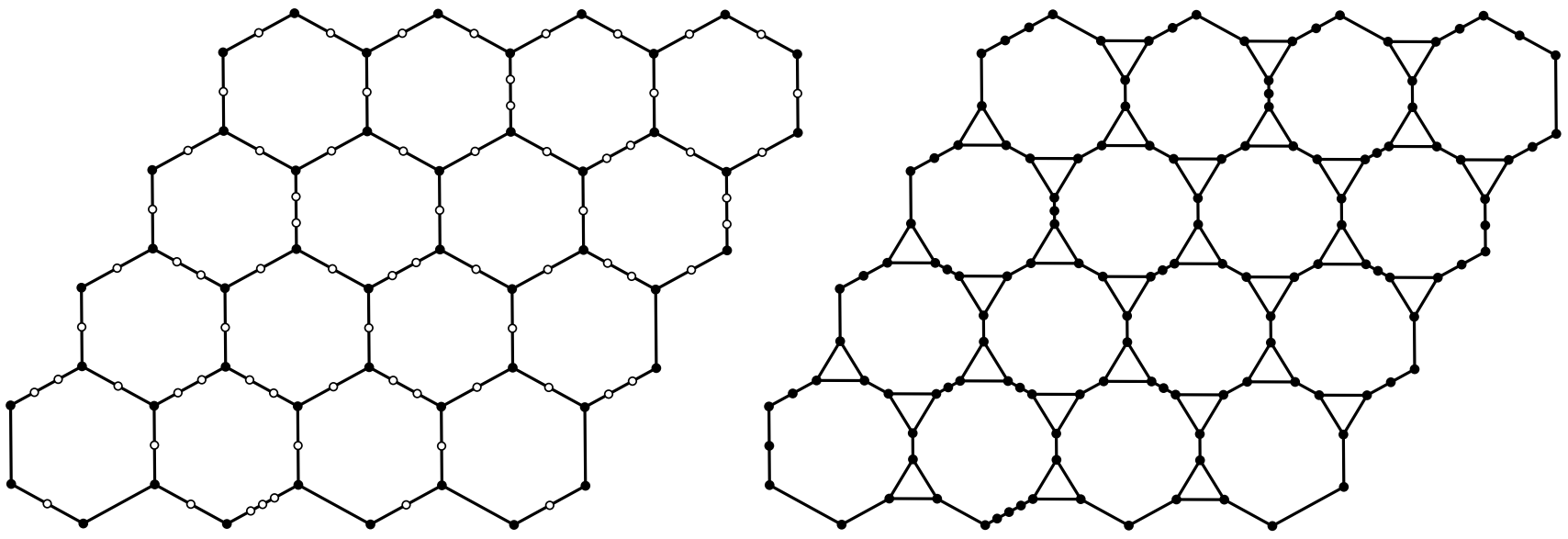
\begin{figure}[t!]
    \centering
\begin{tikzpicture}[
  x={(2.4433085bp,-0.007723bp)},
  y={(-0.0109385bp,1.3373335bp)},
  color=black,
  line width=0.6bp,
  line join=round,
  line cap=round
]

  \newcommand{\wallDots}[1]{%
    \foreach \p in {#1} {
      \fill \p circle[radius=1bp];
    }
  }

  \newcommand{\wallTriangle}[3]{%
    \begin{scope}[shift={(#1,#2)}]
      \draw (-2,{-2*#3}) -- (2,{-2*#3})
        -- (0,{4*#3}) -- cycle;
      \wallDots{(-2,{-2*#3}),(2,{-2*#3}),(0,{4*#3})}
    \end{scope}
  }

    \foreach \r in {0,...,3} {
    \begin{scope}[shift={({6*\r},{18*\r})}]
      \foreach \x in {0,12,...,48} {
        \draw (\x,6) -- (\x,18);
        \wallDots{(\x,6),(\x,18)}
      }
      \foreach \x in {0,12,24,36} {
        \draw (\x,18) -- ++(6,6) -- ++(6,-6);
        \ifnum\r=0
          \draw (\x,6) -- ++(6,-6) -- ++(6,6);
          \wallDots{({\x+6},0)}
        \fi
        \ifnum\r=3
          \wallDots{({\x+6},24)}
        \fi
      }
      \ifnum\r<3
        \draw (48,18) -- (54,24);
      \fi
    \end{scope}
  }

  \foreach \y/\xs in {
    75/{21,27,33,39,45,51,57,63},
    68/42,
    66/{18,30,54,66},
    64/42,
    58/52,
    57/{15,21,27,33,39,45,57,63},
    56/50,
    50/{24,60},
    48/{12,36,48},
    46/{24,60},
    40/{14,34,50},
    39/{9,21,27,39,45,57},
    38/{16,32,52},
    30/{6,18,30,42},
    22/{4,16,20,32,52},
    21/{9,27,39,45},
    20/{2,14,22,34,50},
    12/{12,24,36},
    4/22,
    3/{3,15,21,33,45},
    2/20
  } {
    \foreach \x in \xs {
      \fill (\x,\y) circle[radius=0.96bp];
      \fill[white] (\x,\y) circle[radius=0.64bp];
    }
  }

  \begin{scope}[xshift=154.875bp,yshift=-0.23bp]

        \foreach \r in {0,1,2} {
      \begin{scope}[shift={({6*\r},{18*\r})}]
        \foreach \x in {6,18,30,42} {
          \wallTriangle{\x}{24}{1}
          \wallTriangle{\x+6}{18}{-1}
          \draw ({\x+2},22) -- ++(2,-2);
          \ifnum\x<42
            \draw ({\x+8},20) -- ++(2,2);
          \fi
        }
      \end{scope}
    }

    \foreach \x in {12,24,36} {
      \wallTriangle{\x}{6}{1}
      \wallTriangle{\x+18}{72}{-1}
      \foreach \r in {0,...,3}
        \draw ({\x+6*\r},{10+18*\r}) -- ++(0,4);
    }

        \draw (18,64) -- (18,72) -- (24,78) -- (28,74)
          (32,74) -- (36,78) -- (40,74)
          (44,74) -- (48,78) -- (52,74)
          (56,74) -- (60,78) -- (66,72)
                  -- (66,60) -- (62,56)
          (56,38) -- (60,42) -- (60,50)
          (50,20) -- (54,24) -- (54,32)
          (38,4)  -- (42,0)  -- (48,6) -- (48,14)
          (26,4)  -- (30,0)  -- (34,4)
          (14,4)  -- (18,0)  -- (22,4)
          (4,22)  -- (0,18)  -- (0,6)
                  -- (6,0)   -- (10,4)
          (6,28)  -- (6,36)  -- (10,40)
          (12,46) -- (12,54) -- (16,58);

        \wallDots{
      (24,78),(36,78),(48,78),(60,78),
      (22,76),(34,76),(46,76),(58,76),
      (63,75),(20,74),(18,72),(66,72),
      (42,66),(66,60),(64,58),(51,57),
      (14,56),(12,54),(24,48),(60,46),
      (60,42),(58,40),(15,39),(33,39),
      (51,39),(8,38),(6,36),(54,24),
      (52,22),(15,21),(21,21),(33,21),
      (2,20),(0,18),(0,12),(0,6),
      (48,6),(21,3),(20,2),(19,1),
      (6,0),(18,0),(30,0),(42,0)
    }

  \end{scope}

  \pgfresetboundingbox
  \path[use as bounding box]
    (-10.69689bp,-10.82437bp)
    rectangle (325.649bp,114.348615bp);

\end{tikzpicture}
    \caption{A subdivision of the $5$-wall (left) and its line graph (right).}
    \label{fig:wallandline}
\end{figure}

We also need another statement of the Grid Theorem. For an integer $q\geq 2$, the \textit{$q$-wall} is the $q$-by-$q$ hexagonal grid, which is a $(2q^2-2)$-vertex planar graph of maximum degree $3$ and treewidth exactly $q$. See \Cref{fig:wallandline}.

\begin{theorem}[Robertson and Seymour \cite{GMV}; see also Chekuri and Chuzhoy \cite{ChCh}]\label{thm:RSPW}
For every $q\in\poi$, there exists $c_{\ref{thm:RSPW}}=c_{\ref{thm:RSPW}}(q)\in\poi$ such that every graph of treewidth at least $c_{\ref{thm:RSPW}}$ has subgraph isomorphic to some subdivision of the $q$-wall.
\end{theorem}

We are now ready to prove \Cref{lem:bnddtdintersect}, which we restate: 

\bnddtdintersect*
\begin{proof}
We will show that
$$c_{\ref{lem:bnddtdintersect}}=c_{\ref{lem:bnddtdintersect}}(q,r,s)=s^{r^2}(c_{\ref{thm:RSPW}}(q)+1)$$
satisfies the lemma.

By \Cref{lem:partition} applied to $G[S]$ with $b=3$, we have the following.

\sta{\label{st:partitionapp} There exists a partition of $S$ into some $p\in\poi$ sets $S_1,\ldots,S_p$ such that the following hold.
\begin{itemize}[itemsep=1.5mm,topsep=3pt]
    \item For every $i\in\{1,\ldots,p\}$, $G[S_i]$ is connected and $|S_i|\leq s^{r^2}$.
    \item Let $Y_1,\ldots,Y_p\subseteq S$ such that $Y_i\subseteq S_i$ and $|Y_i|\leq 3$ for every $i\in\{1,\ldots,p\}$. Then there exist $Z_1,\ldots,Z_p\subseteq S$ such that $Y_i\subseteq Z_i\subseteq S_i$ and $G[Z_i]$ is connected for every $i\in\{1,\ldots,p\}$, and $\tw(G[Z_1\cup\cdots\cup Z_p])\leq t^{s-1}+2$.
\end{itemize}}

Henceforth, let $S_1,\ldots,S_p$ be as in \eqref{st:partitionapp}, and let $\mca{S}=\{S_1,\ldots,S_p\}$. Since $|S_i|\leq s^{r^2}$ for every $i\in \{1,\ldots, p\}$, it follows from \Cref{obs:smallcontract} and the choice of $c_{\ref{lem:bnddtdintersect}}$ that $\tw(G/\mca{S})>c_{\ref{thm:RSPW}}(q)$. Thus, by \Cref{thm:RSPW}, $G/\mca{S}$ has a subgraph isomorphic to some subdivision of the $q$-wall. In particular, $G/\mca{S}$ has a subgraph $W$ of maximum degree at most three and treewidth $q$.

We choose $Y_1,\ldots,Y_p\subseteq S$ as follows. Let 
$$I=\{i\in\{1,\ldots,p\}:v_i\in V(W)\}.$$ Since $W$ has maximum degree at most three, and by the definition of $G/\mca{S}$, we may choose $(Y_i:i\in I)$, where $Y_i$ is a nonempty set of at most three vertices in $S_i$ for each $i\in I$, such that the following hold.
\begin{itemize}[itemsep=1.5mm,topsep=3pt]
    \item For $w\in V(W)\setminus\{v_1,\ldots,v_p\}$ and every $i\in I$, if $v_iw\in E(W)$, then there is an edge in $G$ with $w$ as one end and the other end in $Y_i$.
    \item For distinct $i,i'\in I$, if $v_iv_{i'}\in E(W)$, then there is an edge in $G$ with an end in $Y_i$ and an end in $Y_{i'}$.
\end{itemize}
For each $i\in\{1,\ldots,p\}\setminus I$, define $Y_i=\varnothing$. Then, for every $i\in\{1,\ldots,p\}$, we have $Y_i\subseteq S_i$ and $|Y_i|\leq 3$. By the second bullet of \eqref{st:partitionapp}, there exist $Z_1,\ldots,Z_p\subseteq S$ such that $G[Z_i]$ is connected with $Y_i\subseteq Z_i\subseteq S_i$ for every $i\in\{1,\ldots,p\}$, and $\tw(G[Z_1\cup\cdots\cup Z_p])\leq t^{s-1}+2$. 

Let
\[
    X=(V(W)\setminus\{v_1,\ldots,v_p\})\cup(Z_1\cup\cdots\cup Z_p).
\]
Since $G[Z_1],\ldots,G[Z_p]$ are connected, it follows from the construction of $Y_i\subseteq Z_i\subseteq S_i$ for $i\in\{1,\ldots,p\}$ that
\[
    (\{w\}:w\in V(W)\setminus\{v_1,\ldots,v_p\};\ Z_i:i\in I)
\]
is a $W$-model in $G[X]$. Therefore, $\tw(G[X])\geq\tw(W)\geq q$. Also, $X\cap S=Z_1\cup\cdots\cup Z_p$, and hence 
$$\tw(G[X\cap S])=\tw(G[Z_1\cup\cdots\cup Z_p])\leq t^{s-1}+2.$$
This completes the proof of \Cref{lem:bnddtdintersect}.
\end{proof}

\subsection{Using bounded expansion}\label{subsec:expansion} In this subsection, we give a proof of \Cref{thm:main}. We need to mention several results from the literature, beginning with the following three. (We do not need the definitions of ``bounded expansion'' and ``treedepth.'' Rather, we only need \Cref{cor:expansiontopath} below, which follows directly from 
Theorems~\ref{thm:dvorak}, \ref{thm:expansiontocolor} and \ref{thm:tdtopath}.)

\begin{theorem}[Dvo\v{r}\'ak~{\cite[Theorem~3]{Dvorak}}]\label{thm:dvorak}
Let $\mca{G}$ be a hereditary class that excludes a complete graph, a complete bipartite graph, and all subdivisions of some fixed graph. Then $\mca{G}$ has ``bounded expansion.''
\end{theorem}

Let $\kappa\in \poi$ and let $G$ be a graph. A \textit{$\kappa$-coloring} of $G$ is a partition  $\mca{V}=(V_1,\ldots,V_{\kappa})$ of $V(G)$, where $V_1,\ldots,V_{\kappa}$ may be empty. For a $\kappa$-coloring $\mca{V}=(V_1,\ldots,V_{\kappa})$ of $G$ and every $K\subseteq\{1,\ldots,\kappa\}$, we define
$$G_{\mca{V},K}=G\left[\bigcup_{k\in K}V_k\right].$$

\begin{theorem}[Ne\v{s}et\v{r}il and Ossona de Mendez~{\cite[Theorem~7.1, (5)$\Rightarrow$(2)]{expansion}}]\label{thm:expansiontocolor}
For every graph class $\mca{G}$ of bounded expansion and every $\nu\in\poi$, there is a constant $\kappa=\kappa(\mca{G},\nu)\in\poi$ such that for every graph $G\in \mca{G}$, there is a $\kappa$-coloring $\mca{V}=(V_1,\ldots, V_{\kappa})$ of $G$ such that for every $K\subseteq\{1,\ldots,\kappa\}$ with $|K|\leq \nu$, the ``tree-depth'' of $G_{\mca{V},K}$ is at most $|K|$.
\end{theorem}

\begin{theorem}[Ne\v{s}et\v{r}il and Ossona de Mendez \cite{expansionbook}]\label{thm:tdtopath}
Let $G$ be a graph of ``tree-depth'' at most $k\in \poi$. Then there is no path of length $2^k-1$ in $G$.
\end{theorem}

For $\kappa,\nu\in \poi$, we say that a $\kappa$-coloring $\mca{V}=(V_1,\ldots,V_{\kappa})$ of a graph $G$ is \textit{$\nu$-crumpled} if for every $K\subseteq\{1,\ldots,\kappa\}$ with $|K|\leq \nu$, there is no path of length $2^{\nu}$ in $G_{\mca{V},K}$. The following is an immediate corollary of the above three results: 

\begin{corollary}\label{cor:expansiontopath}
    Let $\mca{G}$ be a hereditary class that excludes a complete graph, a complete bipartite graph, and all subdivisions of some fixed graph. Then, for every $\nu\in\poi$, there is a constant $\kappa=\kappa(\mca{G},\nu)\in\poi$ such that every graph $G\in \mca{G}$ admits a $\nu$-crumpled $\kappa$-coloring.
\end{corollary}

We also need the following well-known\footnote{We ask for the reader's indulgence here; it is rather easier to ``see'' why \Cref{obs:longwall} holds than to write down a proof.} observation:

\begin{observation}[See \cite{Aboulker,tw7}]\label{obs:longwall}
For all integers $d\geq 1$ and $r\geq 2$, there is a constant $c_{\ref{obs:longwall}}=c_{\ref{obs:longwall}}(d,r)\in\poi$ such that every graph with an induced minor isomorphic to the $c_{\ref{obs:longwall}}$-wall has an induced subgraph isomorphic to either a $(\geq d)$-subdivision of the $r$-wall or the line graph of a $(\geq d)$-subdivision of the $r$-wall.
\end{observation}

Finally, we need a corollary of the main result of \cite{tw16}, derived in \cite{polypw}. Let $G$ be a graph and let $\mf{c}=(\{x_1\},\ldots,\{x_p\};B_1,\ldots, B_q)$ be a $(p,q)$-constellation in $G$ where $p,q\in \poi$. For $d\in \poi$, we say that $\mf{c}$ is \textit{$d$-ample} if for all distinct $i,i'\in\{1,\ldots,p\}$ and every $j\in\{1,\ldots,q\}$, the distance in $G[B_j\cup\{x_i,x_{i'}\}]$ between $x_i$ and $x_{i'}$ is at least $d+2$.

\begin{lemma}[Chudnovsky, Hajebi, Spirkl \cite{tw16}; see Hajebi {\cite[Corollary~3.8]{polypw}}]\label{lem:compbip}
For all $d,h,p,q,r\in\poi$, there is a constant $c_{\ref{lem:compbip}}=c_{\ref{lem:compbip}}(d,h,p,q,r)\in\poi$ such that for every graph $G$ with an induced minor isomorphic to $K_{c_{\ref{lem:compbip}},c_{\ref{lem:compbip}}}$, one of the following holds.
\begin{enumerate}[label=\textup{(\alph*)}]
    \item\label{cor:compbip_a} $G$ has an induced subgraph isomorphic to $K_{r,r}$.
    \item\label{cor:compbip_b} For every planar graph $H$ on $h$ vertices, $G$ has an induced minor isomorphic to $H$.
    \item\label{cor:compbip_c} There is a $d$-ample $(p,q)$-constellation in $G$.
\end{enumerate}
\end{lemma}

We are now in a position to prove our main result, which we restate:

\thin*

\begin{proof}
Choose an integer $t\geq 2$ for which $K_t,K_{t,t}\notin\mca{G}$. We may assume that $\tau=2$ does not satisfy the theorem. So there exist $\gamma_0,\nu_0\in\poi$ such that every $(\nu_0,2)$-thin graph $G\in\mca{G}$ satisfies $\tw(G)<\gamma_0$. Let
$c=c_{\ref{obs:longwall}}(\nu_0,\gamma_0)$
and let
$s=c_{\ref{lem:compbip}}(\nu_0,2c^2-2,\gamma_0,\gamma_0,t)+1$. We will show that $\tau=t^{s-1}+2$ satisfies the theorem. (Note that $\tau$ depends only on $\mca{G}$.)
\medskip

First, we show that:

\sta{\label{st:noample} Let $G\in\mca{G}$. Then $G$ has no induced subgraph isomorphic to $K_{t,t}$ and no induced minor isomorphic to the $c$-wall, and there is no $\nu_0$-ample $(\gamma_0,\gamma_0)$-constellation in $G$.}

The first assertion is immediate since $K_{t,t}\notin\mca{G}$. To see the second, suppose that $G$ has an induced minor isomorphic to the $c$-wall. Then, by \Cref{obs:longwall} and the choice of $c$, there is a $(\geq\nu_0)$-subdivision $W$ of the $\gamma_0$-wall such that $G$ has an induced subgraph $G'$ isomorphic to either $W$ or $L(W)$. In either case, $G'$ has a minor isomorphic to the $\gamma_0$-wall, and so $\tw(G')\geq\gamma_0$. Note that $G'\in \mca{G}$; thus, $G'$ is not $(\nu_0,2)$-thin. It follows that $G'$ has a connected induced subgraph $H$ on at most $\nu_0$ vertices with $\tw(H)\geq 3$. Since every cycle in $W$ has length greater than $\nu_0$, every set of at most $\nu_0$ vertices of $W$ induces a forest, and every set of at most $\nu_0$ edges of $W$ forms a forest as well. It follows that $H$ is either a tree or the line graph of a tree of maximum degree at most three, and so $\tw(H)\leq 2$ (we omit the details), a contradiction. Next, suppose that there is a $\nu_0$-ample $(\gamma_0,\gamma_0)$-constellation $(\{x_1\},\ldots,\{x_{\gamma_0}\};B_1,\ldots,B_{\gamma_0})$ in $G$. Let $G'=G[\{x_1,\ldots,x_{\gamma_0}\}\cup B_1\cup\cdots\cup B_{\gamma_0}]$. Then $G'\in\mca{G}$ with $\tw(G')\geq\tw(K_{\gamma_0,\gamma_0})=\gamma_0$, and so $G'$ is not $(\nu_0,2)$-thin. In particular, $G'$ has a connected induced subgraph $H$ on at most $\nu_0$ vertices with $\tw(H)\geq 3$. Note that $\dist_{G'}(x_i,x_j)\geq\nu_0+2$ for all distinct $i,j\in\{1,\ldots,\gamma_0\}$. Indeed, between any two consecutive vertices of $\{x_1,\ldots,x_{\gamma_0}\}$ on a path in $G'$, all internal vertices belong to a single $B_k$, and so this part of the path has length at least $\nu_0+2$. Since $H$ is connected with $|V(H)|\leq\nu_0$, it follows that $|V(H)\cap\{x_1,\ldots,x_{\gamma_0}\}|\leq 1$. But now $\tw(H)\leq 2$ (because every component of $H\setminus \{x_1,\ldots, x_{\gamma_0}\}$ is a path), again a contradiction. This proves \eqref{st:noample}.
\medskip

Now, fix $\nu\in\poi$, and let $\mca{G}_{\nu}$ be the class of all $(\nu,\tau)$-thin graphs in $\mca{G}$. Our goal is to prove that $\mca{G}_{\nu}$ has unbounded treewidth.  Recall that $K_t,K_{t,t}\notin\mca{G}_{\nu}$. Also, by the second assertion of \eqref{st:noample}, $\mca{G}_{\nu}$ excludes all subdivisions of the $c$-wall (since every subdivision of a graph has an induced minor isomorphic to that graph). Thus, by \Cref{cor:expansiontopath}, there exists $\kappa\in\poi$ such that every graph $G\in\mca{G}$ admits a $\nu$-crumpled $\kappa$-coloring. Let $\mca{K}=\{K\subseteq\{1,\ldots,\kappa\}:|K|\leq\nu\}$. For $\mca{J}\subseteq\mca{K}$, we say that $\mca{J}$ is \textit{admissible} if for every $q\in\poi$, there exists $G\in\mca{G}$ with $\tw(G)\geq q$ as well as a $\nu$-crumpled $\kappa$-coloring $\mca{V}=(V_1,\ldots,V_{\kappa})$ of $G$ such that $\tw(G_{\mca{V},J})\leq\tau$ for every $J\in\mca{J}$. Observe that in order to prove unbounded treewidth for $\mca{G}_{\nu}$, it suffices to show that $\mca{K}$ is admissible.

Suppose that $\mca{K}$ is not admissible. Observe that $\{\varnothing\}$ is admissible because $\mca{G}$ has unbounded treewidth. Let $\mca{J}$ be a maximal subset of $\mca{K}$ that is admissible, and choose $K\in\mca{K}\setminus\mca{J}$. Let $q\in\poi$, and let $q^+=c_{\ref{lem:bnddtdintersect}}(q,2^{\nu},s)$. Since $\mca{J}$ is admissible, it follows that there exists $G^+\in\mca{G}$ with $\tw(G^+)\geq q^+$ together with a $\nu$-crumpled $\kappa$-coloring $\mca{V}^+=(V^+_1,\ldots,V^+_{\kappa})$ of $G^+$, such that $\tw(G^+_{\mca{V}^+,J})\leq\tau$ for every $J\in\mca{J}$. Recall that $G^+$ is $K_t$-free since $K_t\notin\mca{G}$. From \Cref{lem:compbip}, \eqref{st:noample} and the choice of $s$, it follows that $G^+$ has no induced minor isomorphic to $K_{s,s}$ (recall that $s\geq 2$). Let $S=\bigcup_{k\in K}V^+_k$. Since $\mca{V}^+$ is $\nu$-crumpled, there is no path of length $2^\nu$ in $G^+[S]=G^+_{\mca{V}^+,K}$. 

Therefore, by \Cref{lem:bnddtdintersect} and the choice of $q^+$, there exists $X\subseteq V(G^+)$ with $\tw(G^+[X])\geq q$ and $\tw(G^+[X\cap S])\leq t^{s-1}+2=\tau$. Now, let $G=G^+[X]$, and for every $k\in\{1,\ldots,\kappa\}$, let $V_k=X\cap V^+_k$. Then $G\in\mca{G}$, and observe that $\mca{V}=(V_1,\ldots,V_{\kappa})$ is a $\nu$-crumpled $\kappa$-coloring of $G$ as well. Moreover, $\tw(G_{\mca{V},J})\leq\tw(G^+_{\mca{V}^+,J})\leq\tau$ for all $J\in\mca{J}$, and in addition $\tw(G_{\mca{V},K})=\tw(G^+[X\cap S])\leq\tau$. But now $\mca{J}\cup\{K\}$ is admissible, contrary to the maximality of $\mca{J}$. This completes the proof of \Cref{thm:main}.
\end{proof}

\section{Acknowledgments}

Our thanks to Sophie Spirkl for insightful discussions.

\section{AI declaration}
All proofs and writing are due to the author. ChatGPT was used to proofread the final draft, to search the literature, and to turn an identical drawing of \Cref{fig:wallandline} created by the author using Ipe into TikZ code.

\bibliographystyle{plain}
\bibliography{ref}
\end{document}